\documentclass[reqno, 12pt]{amsart}
\usepackage{dsfont}
\usepackage{amssymb}
\usepackage{mathrsfs}
\usepackage{enumitem}
\usepackage{comment}
\usepackage{tikz}
\usetikzlibrary{arrows.meta}
\usepackage{placeins}
\definecolor{diagramblue}{HTML}{27699C}
\definecolor{diagramred}{HTML}{B23B3B}
\usepackage[backend=biber, style=alphabetic, url=false]{biblatex}
\usepackage[pdfstartview=FitH, pdfborder={0 0 0}, colorlinks=true, citecolor=blue, linkcolor=blue]{hyperref}
\usepackage{aliascnt}

\theoremstyle{plain}
\newtheorem{theorem}{Theorem}[section]

\newaliascnt{conjecture}{theorem}

\aliascntresetthe{conjecture}

\newaliascnt{corollary}{theorem}
\newtheorem{corollary}[corollary]{Corollary}
\aliascntresetthe{corollary}

\newaliascnt{lemma}{theorem}
\newtheorem{lemma}[lemma]{Lemma}
\aliascntresetthe{lemma}

\newaliascnt{fact}{theorem}

\aliascntresetthe{fact}

\newaliascnt{claim}{theorem}

\aliascntresetthe{claim}

\newaliascnt{proposition}{theorem}
\newtheorem{proposition}[proposition]{Proposition}
\aliascntresetthe{proposition}

\newaliascnt{observation}{theorem}
\newtheorem{observation}[observation]{Observation}
\aliascntresetthe{observation}

\theoremstyle{definition}

\newaliascnt{definition}{theorem}

\aliascntresetthe{definition}

\newaliascnt{example}{theorem}

\aliascntresetthe{example}

\theoremstyle{remark}

\newaliascnt{remark}{theorem}

\aliascntresetthe{remark}

\numberwithin{equation}{section}

\newcommand{\R}{\mathbb R}
\newcommand{\Area}{\operatorname{Area}}

\newcommand{\Prob}{\mathbb P}
\newcommand{\dd}{\,d}

\begin{document}
\title{The Burns–Knieper conjecture}
\author{Jian Ge}
\address{School of Mathematical Sciences, Laboratory of Mathematics and Complex Systems, Beijing Normal University, Beijing 100875, P. R. China.}
\email{jge@bnu.edu.cn}
\thanks{NSFC 12371049 and the Fundamental Research Funds for the Central Universities.}

\subjclass[2020]{Primary 53C22; Secondary 53C24, 53C65}
\keywords{No conjugate points, geodesic foliation, Euclidean rigidity, Crofton measure, asymptotic cone}
\begin{abstract}
	We prove the Burns--Knieper conjecture on bounded geodesic foliations: a complete Riemannian plane without conjugate points admitting a geodesic foliation whose leaves have pairwise finite Hausdorff distance is Euclidean. 
	\end{abstract}
\maketitle

\section{Introduction}\label{sec:introduction}
The starting point of this paper is the Burns--Knieper conjecture, posed in 1991 in \cite[Conjecture~0.2]{BK91}. A Riemannian plane is a smooth complete Riemannian surface diffeomorphic to $\R^2$. A bounded geodesic foliation is a foliation by complete geodesic lines whose leaves have pairwise finite Hausdorff distance. The conjecture asserts that a Riemannian plane without conjugate points admitting such a foliation must be isometric to the Euclidean plane.

Guijarro and I proved the conjecture under the additional assumption that the plane admits total curvature in \cite{GG23}. In this paper, we prove the conjecture without additional geometric assumptions.

In fact, we establish a stronger result. 

\begin{theorem}[A common transversal]\label{thm:transversal}
	Let $M$ be a Riemannian plane without conjugate points. If there is a complete geodesic $\gamma$ such that almost every complete geodesic intersects $\gamma$, then $M$ is isometric to the Euclidean plane.
\end{theorem}

A bounded geodesic foliation supplies the common-transversal property in \autoref{thm:transversal}. Thus the Burns--Knieper conjecture follows as a corollary.

\begin{corollary}[The Burns--Knieper conjecture]\label{cor:foliation}
	A Riemannian plane without conjugate points admitting a bounded geodesic foliation is isometric to the Euclidean plane.
\end{corollary}

Croke \cite[Question~1.5]{Cro08} asked whether a complete Riemannian plane must be Euclidean if almost every pair of complete geodesics intersects exactly once. Chen and I answered this question through an asymptotic intersection-probability criterion \cite[Theorem~1.2]{CG26}. Under the no conjugate points assumption, \autoref{thm:transversal} replaces the pairwise almost-everywhere intersection condition by the existence of a single complete geodesic meeting almost every complete geodesic.

Here is the structure of the paper: \autoref{sec:strips} reduces the foliation conjecture to
\autoref{thm:transversal} by comparing strip and sector growth.
In \autoref{sec:area}, a two-line separation argument,
combined with the incidence estimate of \cite{CG26},
gives quadratic area growth and finite Hopf energy.
Finally, \autoref{sec:cone} uses three families in the
asymptotic cone to force distant intersections,
contradicting the tail estimate of \cite{CG26}.

Throughout, $\Gamma$ denotes the space of all oriented complete geodesics modulo translation of their unit-speed parameters. We use the Crofton density normalized by
\begin{equation}\label{eq:normalization}
	dG^*\dd t=dA\dd\theta,\qquad m(H)=\int_HdG^*.
\end{equation}
Here $d\theta$ has mass $2\pi$ on every unit tangent circle. In this convention, a segment of length $L$ has crossing mass $4L$. The phrase \emph{almost every geodesic} refers to the measure $m$ on $\Gamma$.

\section{Bounded strips supply a common transversal}\label{sec:strips}

The exponential map at each point is a diffeomorphism by the assumption of no conjugate points. Consequently every complete geodesic is a proper isometric embedding, distinct geodesic images intersect at most once, and every intersection is transverse. Each closed half-plane bounded by a line is geodesically convex.

The next lemma compares the area growth of bounded strips and positive-angle sectors.

\begin{lemma}\label{lem:growth}
	The following statements hold on any complete Riemannian plane without conjugate points.
	\begin{enumerate}[label=\textup{(\arabic*)},leftmargin=*,beginpenalty=10000]
		\item If \(S\) is the closed strip between disjoint lines at finite Hausdorff distance, then, for each \(p\),
		\begin{equation*}
		\Area(S\cap B(p,R))=O_{S,p}(R+1).
		\end{equation*}
		\item For each \(p\), the radial Jacobi coefficients satisfy
		\begin{equation*}
		\int_1^R J_v(t)\dd t\ge c_p(R-1)^{3/2},
		\qquad v\in T_p^1M,\quad R>1,
		\end{equation*}
		for some \(c_p>0\).
	\end{enumerate}
\end{lemma}

\begin{proof}
	For \textup{(1)}, choose compatible unit-speed parametrizations of the boundary lines $\gamma,\lambda$ such that $d(\gamma(t),\lambda(t))\le C$ for all $t\in\R$ and some $C>0$, as in the synchronization argument in \cite[proof of Theorem~1.1]{GG23}. That argument uses only minimality and finite Hausdorff distance. The geodesic segments joining the two boundary lines
	\begin{equation*}
		\alpha_k=[\gamma(3kC),\lambda(3kC)],\qquad k\in\mathbb Z,
	\end{equation*}
	lie in $S$, have length at most $C$, and are pairwise disjoint. They escape through the two ends and divide $S$ into compact cells with uniformly bounded perimeters. Since every interior geodesic segment minimizes in $M$, Croke's isoperimetric inequality \cite[Theorem~1.2]{Cro08}, extended to polygonal boundaries by smoothing the corners, gives a uniform area bound for these cells. Moreover,
	\begin{equation*}
		d(\gamma(0),\alpha_k)\ge3|k|C-C.
	\end{equation*}
	A minimizing segment from $\gamma(0)$ to a point of $S\cap B(\gamma(0),R)$ stays in the strip and in the ball, and crosses all intervening segments $\alpha_k$. Hence the ball meets only $O(R/C+1)$ cells. Changing the center proves \textup{(1)}.

	For \textup{(2)}, recall that \(J_v(0)=0\) and \(J_v'(0)=1\). Let \(Y_v\) solve the Jacobi equation along \(\gamma_v\), with \(Y_v(-1)=0\) and \(Y_v'(-1)=1\). The absence of conjugate points gives \(Y_v>0\) on \((-1,\infty)\) and \(J_v>0\) on \((0,\infty)\). The Wronskian identity, together with positivity of \(Y_v/J_v\), implies
	\begin{equation*}
		\left(\frac{Y_v}{J_v}\right)'=-\frac{Y_v(0)}{J_v^2},
		\qquad
		\int_1^\infty J_v(t)^{-2}\dd t
		\le\frac{Y_v(1)}{Y_v(0)J_v(1)}\le C_p.
	\end{equation*}
	The last bound follows from continuous dependence on \(v\) and compactness of \(T_p^1M\). Hence H\"older's inequality gives
	\begin{equation*}
		(R-1)^{3/2}
		\le\left(\int_1^R J_v\dd t\right)
		\left(\int_1^R J_v^{-2}\dd t\right)^{1/2}
		\le C_p^{1/2}\int_1^R J_v\dd t,
	\end{equation*}
	which proves \textup{(2)}.
\end{proof}

\begin{lemma}\label{lem:coverage}
	Under the hypotheses of \autoref{cor:foliation}, every complete geodesic that is not a foliation leaf crosses every leaf exactly once. The family of original leaves has Crofton measure zero.
\end{lemma}

\begin{proof}
	Suppose a line $\eta$ crosses a leaf $\lambda$ at $x$ but avoids another leaf $\gamma$. Intersect the closed half-plane of $\lambda$ containing $\gamma$ with the closed half-plane of $\eta$ not containing $\gamma$. This is a positive-angle wedge $W$ based at $x$. It is connected, contains $x$, and avoids $\gamma$, so it lies in the strip between $\lambda$ and $\gamma$. All rays in its initial angular interval remain in $W$, since a second crossing of either boundary line is impossible. Polar integration of \autoref{lem:growth}(2) gives area at least $c(R-1)^{3/2}$, contradicting \autoref{lem:growth}(1).

	A nonleaf line crosses the original leaf through any of its points transversely. Applying the preceding argument proves coverage; uniqueness follows from the one-intersection property.

	The family of original leaves is closed in $\Gamma$: every nonleaf crosses a leaf transversely, and this crossing persists under small perturbations. The tangent directions of original leaves have angular measure zero at every point. Santal\'o's formula shows that, for every ball, the integral over the leaf family of the length inside that ball is zero. Every leaf has positive length inside some ball in a countable exhaustion, so the leaf family has Crofton measure zero.
\end{proof}

\begin{proof}[Proof of \autoref{cor:foliation}]
	By \autoref{lem:coverage}, \autoref{thm:transversal} applies to any original leaf.
\end{proof}

\section{Two lines give quadratic area growth}\label{sec:area}

In the remaining sections, we assume only the hypothesis of \autoref{thm:transversal}. Fix an orientation of the common transversal line $\gamma$ and set $p=\gamma(0)$.

For the area growth estimate, we need a lower bound for the probability that two sampled geodesics intersect. Grouping geodesics according to which ray of $\gamma$ they cross allows us to control the disjoint pairs within each group.

We use blue and red to distinguish these two groups. We disregard the geodesics disjoint from $\gamma$ and those passing through $p$, including $\gamma$ itself. Both excluded families have Crofton measure zero. Each remaining line $g$ has a unique transverse crossing $\gamma(s(g))$. Color the entire line blue if $s(g)<0$ and red if $s(g)>0$. Thus two lines have the same color exactly when their crossing points lie on the same side of $p$ along $\gamma$. The color classes are Borel, since the crossing parameter is continuous. This coloring is independent of the scale.

\begin{observation}\label{lem:separation}
	Let $g, h$ be disjoint lines of the same color. If $g$ is encountered before $h$ when moving from $p$ along the corresponding ray of $\gamma$, then $g$ separates $p$ from the entire line $h$. Consequently, every segment $[p, x]$ with $x\in h$ crosses $g$.
\end{observation}

\begin{proof}
	The segment of $\gamma$ from $p$ to $h\cap\gamma$ crosses $g$ exactly once, so its endpoints lie on opposite sides of $g$. Since $h$ is connected and disjoint from $g$, all of $h$ lies on the side not containing $p$.
\end{proof}

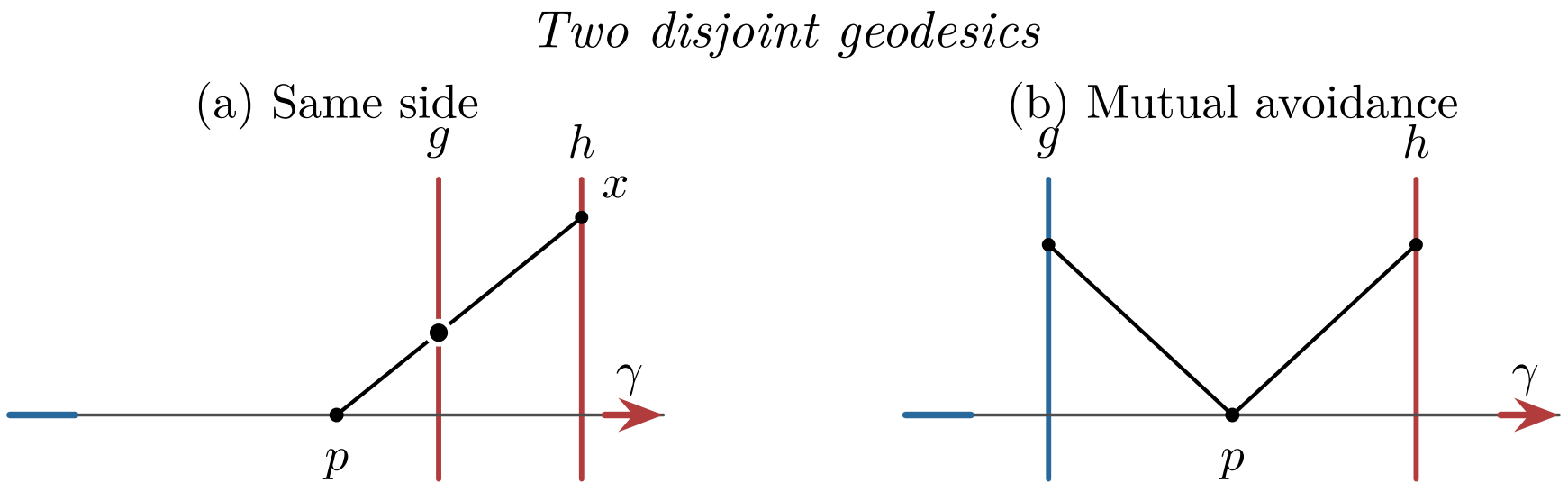
\begin{figure}[!htb]
	\centering
	{\small\textit{Two disjoint geodesics}\par}\smallskip
	\begin{minipage}[t]{.48\linewidth}
		\centering
		\begin{tikzpicture}[x=1cm,y=1cm,font=\footnotesize,line cap=round,line join=round,>=Stealth]
		\path[use as bounding box] (-2.6,-1.12) rectangle (2.6,1.95);
		\node at (0,1.72) {\textup{(a)} Same side};
		\draw[diagramred,line width=1.1pt] (.75,-1.02) -- (.75,1.18) node[above,text=black] {$g$};
		\draw[diagramred,line width=1.1pt] (1.8,-1.02) -- (1.8,1.18) node[above,text=black] {$h$};
		\draw[black!70,line width=.65pt] (-2.4,-.55) -- (2.4,-.55);
		\draw[diagramblue,line width=1.4pt] (-2.4,-.55) -- (-1.92,-.55);
		\draw[diagramred,->,line width=1.4pt] (1.97,-.55) -- (2.4,-.55);
		\node[above left] at (2.4,-.55) {$\gamma$};
		\draw[black,line width=.8pt] (0,-.55) -- (1.8,.9);
		\fill (0,-.55) circle (1.5pt) node[below=3pt] {$p$};
		\fill (1.8,.9) circle (1.4pt) node[above right] {$x$};
		\fill[white] (.75,.05417) circle (2.9pt);
		\fill[black] (.75,.05417) circle (1.9pt);
		\end{tikzpicture}
	\end{minipage}\hfill
	\begin{minipage}[t]{.48\linewidth}
		\centering
		\begin{tikzpicture}[x=1cm,y=1cm,font=\footnotesize,line cap=round,line join=round,>=Stealth]
		\path[use as bounding box] (-2.6,-1.12) rectangle (2.6,1.95);
		\node at (0,1.72) {\textup{(b)} Mutual avoidance};
		\draw[diagramblue,line width=1.1pt] (-1.35,-1.02) -- (-1.35,1.18) node[above,text=black] {$g$};
		\draw[diagramred,line width=1.1pt] (1.35,-1.02) -- (1.35,1.18) node[above,text=black] {$h$};
		\draw[black!70,line width=.65pt] (-2.4,-.55) -- (2.4,-.55);
		\draw[diagramblue,line width=1.4pt] (-2.4,-.55) -- (-1.92,-.55);
		\draw[diagramred,->,line width=1.4pt] (1.97,-.55) -- (2.4,-.55);
		\node[above left] at (2.4,-.55) {$\gamma$};
		\draw[black,line width=.8pt] (-1.35,.7) -- (0,-.55) -- (1.35,.7);
		\fill (0,-.55) circle (1.5pt) node[below=3pt] {$p$};
		\fill (-1.35,.7) circle (1.4pt);
		\fill (1.35,.7) circle (1.4pt);
		\end{tikzpicture}
	\end{minipage}
	\caption{Two-line separation.
(a) Disjoint lines of the same color. 
(b) Disjoint lines of opposite colors.}
	\label{fig:separation}
\end{figure}

\FloatBarrier

For $R>0$, let $\Gamma_R$ be the family of oriented complete geodesics meeting $B(p,R)$, and let $m_R=m(\Gamma_R)$. Let $P_R$ be the probability that two independent samples from $\Gamma_R$ according to the probability measure $dG^*/m_R$ intersect transversely somewhere in $M$. Coincident pairs, including opposite orientations of the same image, are null. Crofton and Santal\'o give

\begin{equation}\label{eq:crofton}
	m\{g:g\cap[x,y]\ne\varnothing\}=4d(x,y),
\end{equation}
\begin{equation}\label{eq:line-mass}
	2\pi \Area(B(p,R))\le 2Rm_R\le2\pi \Area(B(p,2R)).
\end{equation}
In particular $0<m_R<\infty$. The incidence estimate of \cite[Proposition~2.1]{CG26} is
\begin{equation}\label{eq:incidence}
	P_R\,\frac{\Area(B(p,R))}{R^2}\le32.
\end{equation}

\begin{proposition}\label{prop:area}
	Under the common-transversal hypothesis, there is a universal constant $C$ such that
	\begin{equation*}
		\Area(B(p,R))\le CR^2\qquad(R>0).
	\end{equation*}
\end{proposition}

\begin{proof}
	Two lines sampled independently from $\Gamma_R$ according to the probability measure $dG^*/m_R$ have the same color with probability at least $1/2$.

	Fix $h\in\Gamma_R$ and choose any $x\in h\cap B(p,R)$. By \autoref{lem:separation}, every same-colored line disjoint from $h$ and encountered before it from $p$ along their common ray crosses $[p,x]$. The segment $[p,x]$ has length less than $R$, so \eqref{eq:crofton} bounds the conditional probability by $4R/m_R$. Integrating over $h$ and allowing either sampled line to be encountered first gives
	\begin{equation*}
		\Prob\{\text{same color and disjoint}\}\le\frac{8R}{m_R}.
	\end{equation*}
	No measurable choice of $x$ is needed: the bound holds for the measurable inner integral with each $h$ fixed.

	The same-color event is covered by intersection and disjointness. Therefore \eqref{eq:incidence} and $m_R\ge \Area(B(p,R))/R$, from \eqref{eq:line-mass}, give
	\begin{equation}\label{eq:two-line}
		\frac12\le P_R+\frac{8R}{m_R}\le C\,\frac{R^2}{\Area(B(p,R))}.
	\end{equation}
	Enlarging $C$ proves the claim.
\end{proof}

Let \(U\) be the Riccati solution supplied by Hopf's construction \cite[Lemma~2.2]{BE13}. Applying \cite[Propositions~3.1--3.2]{CG26} to the quadratic area bound above, we obtain
\begin{equation*}
	E=\frac1{2\pi}\int_M\int_{T_x^1M}U(v)^2\dd\theta_x(v)\dd A(x)<\infty,
\end{equation*}
and
\begin{equation*}
	\lim_{R\to\infty}\frac{\Area(B(p,R))}{R^2}=\pi+\frac E2.
\end{equation*}
If $E=0$, the equality case of \cite[Theorem~1]{BE13} gives flatness. Therefore to prove our main theorem, it remains to exclude $E>0$.

\section{Three cone families force distant intersections}\label{sec:cone}

For $\Theta>0$, let $C_\Theta$ be the metric completion of
\begin{equation*}
	(0,\infty)\times(\R/\Theta\mathbb Z),\qquad d\rho^2+\rho^2d\vartheta^2,
\end{equation*}
and denote its vertex by $o$. We use three results of Chen--Ge with the all-orientation normalization \eqref{eq:normalization}. Since $E<\infty$, we have
\begin{equation}\label{eq:cone}
	(M,r^{-1}d,p)\longrightarrow(C_\Theta,o),\qquad \Theta=2\pi+E,
\end{equation}
in pointed Gromov--Hausdorff topology \cite[Theorem~4.1]{CG26}. Second, the family of lines crossing both indicated segments satisfies
\begin{equation}\label{eq:four}
	m\bigl(H([a,b],[c,d])\bigr)
	\ge2|d(a,c)+d(b,d)-d(a,d)-d(b,c)|
\end{equation}
by \cite[Lemma~5.3]{CG26}. Finally, let $N_r(T)$ be the product measure of ordered pairs in $\Gamma_r^2$ whose transverse intersection lies outside $B(p,(T+1)r)$. By \cite[Proposition~6.1]{CG26}, for every $\eta>0$ there exists $T>2$ such that
\begin{equation}\label{eq:tail}
	\limsup_{r\to\infty}\frac{N_r(T)}{r^2}<\eta.
\end{equation}
Here $T$ is fixed before $r\to\infty$.

Our original motivation was to capture the geometry at infinity
of $M$, inspired by Shioya's construction, in the total-curvature
setting, of lines joining ideal points at distance greater
than $\pi$ \cite[Proposition~1.1.5]{Shi96}.The limiting cone retains a line $\gamma_\infty$ through its vertex arising as a limit of $\gamma$. When $\Theta>2\pi$, one side of $\gamma_\infty$ has angular width greater than $\pi$, allowing a marked family of lines disjoint from it. Upon transfer to $M$, we choose the first markers of two auxiliary families directly on the positive and negative halves of $\gamma$, thereby fixing their colors. Pairing each color class of the first family with the corresponding auxiliary family then yields a contradiction through the separation argument and the tail estimate.

\begin{lemma}\label{lem:cone}
	Suppose $\Theta>2\pi$, and let $\gamma_\infty:\R\to C_\Theta$ be a unit-speed line with $\gamma_\infty(0)=o$. There exist pairs of disjoint closed geodesic segments
	\begin{equation*}
		S_j^1=[a_j,b_j],\qquad S_j^2=[c_j,d_j],\qquad j\in\{A,+,-\},
	\end{equation*}
	contained in $B_{C_\Theta}(o,1)$, with $S_+^1\subset\gamma_\infty((0,\infty))$ and $S_-^1\subset\gamma_\infty((-\infty,0))$. Let $\mathcal A,\mathcal B_+,\mathcal B_-$ be the families of complete lines meeting the two segments of the respective pairs. Then:
	\begin{enumerate}[label=\textup{(\arabic*)},leftmargin=*]
		\item All lines in these families avoid a common neighborhood of $o$.
		\item For each $\sigma\in\{+,-\}$, every line of $\mathcal A$ is disjoint from every line of $\mathcal B_\sigma$. Every radial segment from $o$ to $S_A^1$ avoids all lines of $\mathcal B_\sigma$, and every radial segment from $o$ to $S_\sigma^1$ avoids all lines of $\mathcal A$.
		\item For each $j\in\{A,+,-\}$,
		\begin{equation*}
		d(a_j,c_j)+d(b_j,d_j)-d(a_j,d_j)-d(b_j,c_j)\ne0.
		\end{equation*}
	\end{enumerate}
\end{lemma}

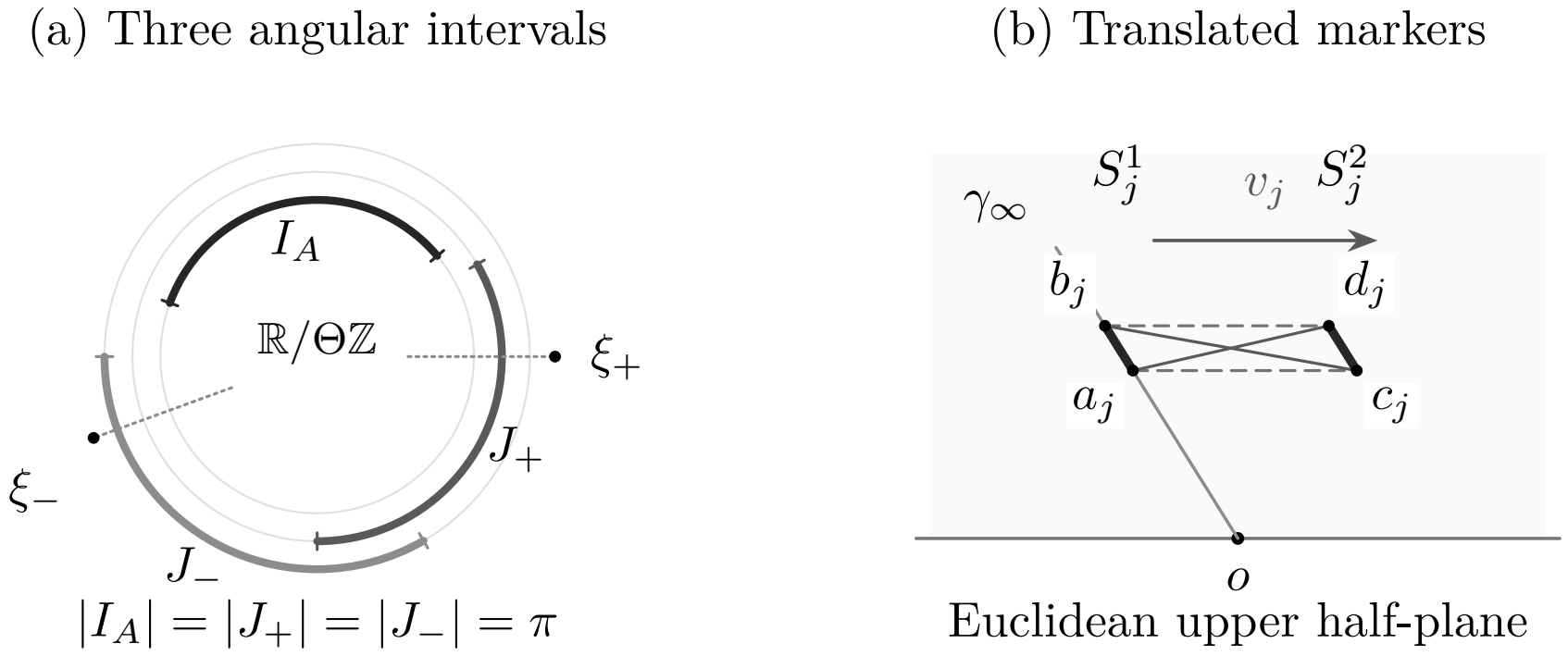
\begin{figure}[!htb]
	\centering
	\begin{minipage}[t]{.48\linewidth}
		\centering
		\begin{tikzpicture}[x=1cm,y=1cm,font=\footnotesize,line cap=round,line join=round]
		\path[use as bounding box] (-2.6,-2.05) rectangle (2.6,2.55);
		\node at (0,2.32) {\textup{(a)} Three angular intervals};
		\foreach \rad in {1.12,1.32,1.52}
		\draw[black!12,line width=.4pt] (0,0) circle (\rad);
		\draw[black!85,line width=1.6pt] (40:1.12) arc[start angle=40,end angle=160,radius=1.12];
		\draw[black!65,line width=1.6pt] (270:1.32) arc[start angle=270,end angle=390,radius=1.32];
		\draw[black!45,line width=1.6pt] (180:1.52) arc[start angle=180,end angle=300,radius=1.52];
		\foreach \ang in {40,160}
		\draw[black!85,line width=.6pt] (\ang:1.06) -- (\ang:1.18);
		\foreach \ang in {270,390}
		\draw[black!65,line width=.6pt] (\ang:1.26) -- (\ang:1.38);
		\foreach \ang in {180,300}
		\draw[black!45,line width=.6pt] (\ang:1.46) -- (\ang:1.58);
		\draw[black!45,densely dotted,line width=.6pt] (0:.65) -- (0:1.70);
		\draw[black!45,densely dotted,line width=.6pt] (200:.65) -- (200:1.70);
		\fill (0:1.70) circle (1.2pt) node[right=3pt] {$\xi_+$};
		\fill (200:1.70) circle (1.2pt) node[below left=2pt] {$\xi_-$};
		\node at (100:.84) {$I_A$};
		\node at (335:1.57) {$J_+$};
		\node at (240:1.76) {$J_-$};
		\node[font=\scriptsize] at (0,.1) {$\R/\Theta\mathbb Z$};
		\node at (0,-1.91) {$|I_A|=|J_+|=|J_-|=\pi$};
		\end{tikzpicture}
	\end{minipage}\hfill
	\begin{minipage}[t]{.48\linewidth}
		\centering
		\begin{tikzpicture}[x=1cm,y=1cm,font=\footnotesize,line cap=round,line join=round,>=Stealth]
		\path[use as bounding box] (-2.6,-.75) rectangle (2.6,3.85);
		\node at (0,3.62) {\textup{(b)} Translated markers};
		\fill[black!2] (-2.2,0) rectangle (2.2,2.75);
		\draw[black!55,line width=.65pt] (-2.3,0) -- (2.3,0);
		\fill (0,0) circle (1.3pt) node[below=2pt] {$o$};
		\coordinate (a) at (-.75,1.20);
		\coordinate (b) at (-.95,1.52);
		\coordinate (c) at (.85,1.20);
		\coordinate (d) at (.65,1.52);
		\coordinate (x) at (-1.30,2.08);
		\draw[black!45,line width=.65pt] (0,0) -- (x);
		\node[above left=1pt] at (x) {$\gamma_\infty$};
		\draw[black!55,densely dashed,line width=.6pt] (a) -- (c) (b) -- (d);
		\draw[black!65,line width=.6pt] (a) -- (d) (b) -- (c);
		\draw[black!85,line width=1.8pt] (a) -- (b) (c) -- (d);
		\foreach \point in {a,b,c,d}
		\fill (\point) circle (1.2pt);
		\node[anchor=north east,fill=white,inner sep=1pt] at (-.81,1.12) {$a_j$};
		\node[anchor=south east,fill=white,inner sep=1pt] at (-1.01,1.60) {$b_j$};
		\node[anchor=north west,fill=white,inner sep=1pt] at (.91,1.12) {$c_j$};
		\node[anchor=south west,fill=white,inner sep=1pt] at (.71,1.60) {$d_j$};
		\node at (-.85,2.60) {$S_j^1$};
		\node at (.75,2.60) {$S_j^2$};
		\draw[->,black!65,line width=.7pt] (-.60,2.13) -- (1.00,2.13) node[midway,above=2pt] {$v_j$};
		\node at (0,-.61) {Euclidean upper half-plane};
		\end{tikzpicture}
	\end{minipage}
	\caption{The three-family cone configuration. \textup{(a)} Three intervals on the same angular circle; $J_\pm$ may overlap. \textup{(b)} Translated markers, with $S_\sigma^1$ on the prescribed ray for $\sigma=\pm$.}
	\label{fig:cone-markers}
\end{figure}

\begin{proof}
	The directions $\xi_+,\xi_-$ of the two rays of $\gamma_\infty$ divide the angular circle $\R/\Theta\mathbb Z$ into arcs of lengths $\alpha,\beta\ge\pi$: otherwise two points on opposite rays could be joined by a shorter path than the one through $o$. Since $\alpha+\beta=\Theta>2\pi$, one arc has length greater than $\pi$. Choose a closed interval $I_A$ of length $\pi$ strictly inside that arc. Its complement is an open interval of length $\Theta-\pi>\pi$ containing both $\xi_+$ and $\xi_-$. Choose closed intervals $J_+,J_-$ of length $\pi$ inside this complement with $\xi_\sigma\in\operatorname{int}J_\sigma$. Slight enlargements can still satisfy
	\begin{equation*}
		\widetilde I_A\cap\widetilde J_+=\widetilde I_A\cap\widetilde J_-=\varnothing.
	\end{equation*}
	No separation between $J_+$ and $J_-$ is required; see \autoref{fig:cone-markers}.

	Each of these $\pi$-sectors is isometric, for the ambient cone distance, to a Euclidean closed upper half-plane \cite[proof of Lemma~5.2]{CG26}. In each sector choose two points $x_j$ and $x_j+v_j$ at the same positive height and strictly inside the unit ball, where $v_j$ is a nonzero horizontal vector. For $j=\sigma\in\{+,-\}$, take $x_j$ on the prescribed ray of $\gamma_\infty$ and let $u_j$ be its outward radial unit vector. For $j=A$, take $u_A$ vertical. In each case $u_j$ and the nonzero horizontal vector $v_j$ are not parallel. For small $h>0$, define the marker endpoints by
	\begin{equation*}
		a_j=x_j-hu_j,\quad b_j=x_j+hu_j,\quad
		c_j=x_j+v_j-hu_j,\quad d_j=x_j+v_j+hu_j.
	\end{equation*}
	The markers lie strictly inside their sectors and the unit ball, and $S_\sigma^1$ lies on the prescribed ray.

	As $h\to0$, the direction and distance from $o$ of every line meeting a marker pair converge uniformly to those of the horizontal line through its centers. For sufficiently small $h>0$, these lines avoid a common neighborhood of $o$ and extend in slightly rotated $\pi$-sectors whose angular intervals lie in the prescribed enlargements. These disjoint angular ranges separate $\mathcal A$ from each $\mathcal B_\sigma$. The radial segments to the first markers stay in the original sectors, which also proves the stated radial avoidance.

	Finally, Euclidean distances give
	\begin{equation*}
		\begin{aligned}
		&d(a_j,c_j)+d(b_j,d_j)-d(a_j,d_j)-d(b_j,c_j)\\
		&\qquad=2|v_j|-|v_j+2hu_j|-|v_j-2hu_j|<0.
		\end{aligned}
	\end{equation*}
	The strict inequality follows from the equality condition in the triangle inequality, since $u_j$ and $v_j$ are not parallel.
\end{proof}

\FloatBarrier

\begin{proof}[Completion of the proof of \autoref{thm:transversal}]
	Suppose $E>0$, and choose $r_\ell\to\infty$. By \eqref{eq:cone}, after passing to a subsequence the lines
	\begin{equation*}
		\gamma_\ell(t)=\gamma(r_\ell t)
	\end{equation*}
	converge locally uniformly to a unit-speed line $\gamma_\infty$ through $o$. This follows by compactness, since their distances in the rescaled metrics equal $|s-t|$. Fix the configuration of \autoref{lem:cone} for this limiting line.

	Transfer the marked endpoints to $(M,r_\ell^{-1}d,p)$ and join each pair by its minimizing segment. For the two first markers on $\gamma_\infty$, use the corresponding segments of $\gamma$ itself: if $S_\sigma^1=\gamma_\infty([s_\sigma,t_\sigma])$, take
	\begin{equation*}
		\gamma([r_\ell s_\sigma,r_\ell t_\sigma]).
	\end{equation*}
	These choices converge to the prescribed markers. Uniqueness of the limiting cone segments gives convergence of the other markers as well; all lie in $B(p,r_\ell)$ for large $\ell$.

	Let $\mathcal A^\ell,\mathcal B_+^\ell,\mathcal B_-^\ell\subset\Gamma_{r_\ell}$ be the families crossing the transferred marker pairs, with the zero-measure exceptions of \autoref{sec:area} removed. They are Borel and have finite mass. By construction, every line of $\mathcal B_+^\ell$ is red and every line of $\mathcal B_-^\ell$ is blue. The nonzero four-distance sums and \eqref{eq:four} give a fixed $q>0$ such that, for all large $\ell$,
	\begin{equation}\label{eq:mass}
		m(\mathcal A^\ell),\quad m(\mathcal B_+^\ell),\quad m(\mathcal B_-^\ell)\ge q r_\ell.
	\end{equation}
	Here $q$ depends only on the fixed cone configuration and is chosen before the tail parameter $T$.

	For each fixed $T>2$ and all large $\ell$, no line of $\mathcal A^\ell$ meets a line of either $\mathcal B_\sigma^\ell$ in $\overline B(p,(T+1)r_\ell)$. Moreover, for $g\in\mathcal A^\ell$ and $h\in\mathcal B_\sigma^\ell$,
	\begin{equation}\label{eq:side}
		[p,x_g]\cap h=\varnothing,\qquad [p,x_h]\cap g=\varnothing,
	\end{equation}
	where $x_g,x_h$ are their crossings with the transferred first markers. These choices do not depend on the orientations of the lines.

	To verify these assertions, anchor each line at its crossing with the transferred first marker. The second crossing has rescaled parameter of absolute value at most $2$, and the limiting marker points are distinct because the two cone markers are disjoint and compact. A hypothetical intersection in the indicated closed ball has parameter of absolute value at most $T+2$ on each line. Compactness gives two selected cone lines with a common point, contrary to \autoref{lem:cone}; compare \cite[proof of Lemma~5.4]{CG26}. Likewise, an intersection of $h$ with $[p,x_g]$ has rescaled parameter of absolute value at most $2$. The segments $[p,x_g]$ converge to the unique radial segment to the limiting marker point, contradicting radial avoidance in \autoref{lem:cone}. The other assertion in \eqref{eq:side} follows in the same way.

	Partition $\mathcal A^\ell=\mathcal A_+^\ell\sqcup\mathcal A_-^\ell$ into its red and blue subfamilies. For each $\sigma\in\{+,-\}$, every pair in $\mathcal A_\sigma^\ell\times\mathcal B_\sigma^\ell$ has the same color. If its lines were disjoint, \autoref{lem:separation} would force the line encountered first from $p$ along their common ray of $\gamma$ to cross the segment from $p$ to the marked point on the other line, contradicting \eqref{eq:side}. Coincident images are excluded by the separation in the closed ball. Thus every such pair intersects transversely outside $B(p,(T+1)r_\ell)$.

	The two product sets are disjoint, so \eqref{eq:mass} gives
	\begin{equation}\label{eq:lower-tail}
		\begin{aligned}
		N_{r_\ell}(T)
		&\ge m(\mathcal A_+^\ell)m(\mathcal B_+^\ell)
		+m(\mathcal A_-^\ell)m(\mathcal B_-^\ell)\\
		&\ge qr_\ell\bigl(m(\mathcal A_+^\ell)+m(\mathcal A_-^\ell)\bigr)
		\ge q^2r_\ell^2.
		\end{aligned}
	\end{equation}
	Choose $T$ in \eqref{eq:tail} with $\eta=q^2$, and keep it fixed. For all sufficiently large $\ell$, \eqref{eq:lower-tail} contradicts \eqref{eq:tail}. Therefore $E=0$, and the area-growth equality case gives the Euclidean metric.
\end{proof}

\section*{AI assistance disclosure}
The main mathematical ideas and proof strategy were developed by the author. AI tools were used to assist with checking and streamlining the proofs, English-language editing, and the preparation of TikZ figures. The author takes full responsibility for all mathematical arguments and conclusions in this paper.
\printbibliography

\end{document}